\documentclass[11pt]{article}
\usepackage{amsmath,amssymb,amsthm,mathtools}
\usepackage[hidelinks]{hyperref}
\usepackage{microtype}
\usepackage[margin=0.85in]{geometry}
\usepackage{tikz}
\newtheorem{theorem}{Theorem}[section]
\newtheorem{proposition}[theorem]{Proposition}
\newtheorem{lemma}[theorem]{Lemma}
\newtheorem{corollary}[theorem]{Corollary}
\theoremstyle{definition}

\newcommand{\R}{\mathbf R}

\newcommand{\bG}{\mathbf G}
\DeclareMathOperator{\Comm}{Comm}
\DeclareMathOperator{\Isom}{Isom}
\DeclareMathOperator{\covol}{covol}
\DeclareMathOperator{\vol}{vol}
\DeclareMathOperator{\SL}{SL}

\title{\textbf{Hidden symmetries and finite covers \\ of arithmetic orbifolds}}
\author{D. B. McReynolds, Brian Wen}
\date{}
\hypersetup{pdftitle={Hidden symmetries and finite covers of arithmetic orbifolds}, pdfauthor={D. B. McReynolds, Brian Wen}}

\begin{document}
\maketitle


\begin{abstract}
\noindent For every semisimple Lie group $H$ with finite center and no compact factors, we prove the number of conjugacy classes of subgroups of an irreducible arithmetic lattice in $H$ that are conjugate in $H$ to a given finite-index subgroup is bounded by a polynomial in the covolume of that subgroup, uniformly in the lattice. Geometrically, the bound controls how many inequivalent, finite covers of an arithmetic locally symmetric orbifold can be isometric, resolving conjecture of Belolipetsky and Lubotzky.
\end{abstract}

\section{Introduction}

For a locally symmetric orbifold $X =\Gamma\backslash \widetilde{X}$ and a finite cover $Y\to X$, an isometry of $Y$ need not descend to $X$ and two inequivalent covers of $X$ can be isometric. Both phenomena are controlled by the commensurator of $\Gamma$. Elements of the commensurator induce isometries between finite covers of $X$ and descend to $X$ precisely when they normalize $\Gamma$. These are often referred to as hidden symmetries and have been extensively studied; see \cite{NR,FW,FW2}. One has a desire to control these types of hidden symmetries for a variety of reasons like inverse symmetry problems, counting problems, and in the production of isospectral or length isospectral orbifolds to name a few. We now introduce the basic setup for our work.

We start with a connected semisimple Lie group $H$ with finite center, no compact factors, and a fixed Haar measure. Associated to $H$ is a symmetric space $\widetilde{X}$ that $H$ acts on via isometries. Given a lattice $\Gamma < H$, every finite-index subgroup $\Delta < \Gamma$ yields a finite cover $\Delta\backslash \widetilde{X} \to \Gamma\backslash \widetilde{X}$. Via basic covering space theory, we know such covers are determined, up to covering equivalence, by conjugacy in $\Gamma$. Non-conjugate, finite-index subgroups of $\Gamma$ that are conjugate in $H$ produce inequivalent, isometric covers of $X$. In their work on counting lattices and manifolds, Belolipetsky--Lubotzky conjectured that the number of non-conjugate subgroups of $\Gamma$ conjugate to $\Delta$ in $H$ is at most $\covol_H(\Delta)^{c_H}$ once this covolume is large, with $c_H$ depending only on $H$ \cite[Conjecture~5.1]{BL}. We prove this for an explicit $c_H$ as a corollary of our main result that requires a small amount of additional notation. Write $r$ for the largest rank of an absolutely simple factor of the complexified Lie algebra of $H$ and put $a_H=2r+3$. Let $\eta_H>0$ be a Kazhdan--Margulis lower bound for the covolume of a lattice in $H$.

\begin{theorem}\label{thm:main}
For every irreducible arithmetic lattice $\Gamma<H$ and every finite-index subgroup $\Delta<\Gamma$,
\[ \#\{h\Delta h^{-1}\subseteq\Gamma:h\in H\}\le\eta_H^{-(a_H+1)}\covol_H(\Delta)^{a_H+1}. \]
\end{theorem}

For $\covol_H(\Delta)\ge\eta_H^{-(a_H+1)}$ the bound is at most $\covol_H(\Delta)^{a_H+2}$. Consequently, taking $c_H = a_H+2$ gives the form conjectured in \cite{BL}. If $\Gamma$ is not arithmetic the count is elementary. By Margulis' commensurator criterion $\Comm_H(\Gamma)$ is a lattice containing $\Gamma$ \cite{Margulis}. Every $h\in H$ with $h\Delta h^{-1}\subseteq\Gamma$ lies in it, so the subgroups $h\Delta h^{-1}$ lie in a single $\Comm_H(\Gamma)$--orbit, of size at most $[\Comm_H(\Gamma):\Delta]\le\covol_H(\Delta)/\eta_H$. Since every lattice in a simple group is irreducible, Theorem~\ref{thm:main} yields the following corollary.

\begin{corollary}\label{cor:BL}
Conjecture~5.1 of \cite{BL} holds for every connected simple Lie group with finite center, with an exponent depending only on the rank of its complexified Lie algebra.
\end{corollary}

The proof of Theorem~\ref{thm:main} counts the possible conjugating elements modulo a maximal lattice $\Lambda$ containing $\Gamma$. The lattice $\Lambda$ is the stabilizer of a tuple of facets in the Bruhat--Tits buildings at the finite places. A conjugating element moves that tuple to one fixed by a subgroup of the parahorics whose index is at most the index of $\Delta$. The local observation is that a facet with a small orbit under a chamber stabilizer has a nearby projection chamber. Chamber orbits grow at least exponentially in the Weyl length, even when the residue field is small, and this bounds the number of possible fixed facets uniformly over the finite places. Belolipetsky and Lubotzky used fixed sets in buildings to bound conjugators for certain congruence subgroups \cite[Proposition~5.2]{BL}. The main idea in our proof is that when $\Delta$ is a non-congruence subgroup, we can pass to the congruence hull (i.e.~the smallest congruence subgroup containing it) which one may as well take to be $\Lambda$. Our local estimate uses only the index in a parahoric and thus can be applied to the adelic closure of an arbitrary finite-index subgroup. Finally, we note that coset counting is related to commensurator growth \cite{ALN}, where one bounds the index of the intersection of a lattice with its conjugates by elements of the commensurator.

\subsection*{Acknowledgments and AI Disclosure:} The first author began thinking about Conjecture 5.3 in \cite{BL} many years ago with Nick Miller and thanks him for many discussions on this topic.

Fable 5.2 was used in the post-production phase by the first author who needs reading/writing assistance due to vision issues. This helped in restructuring the paper, the production of preliminary background material, and in cleaning up/simplifying some of the proofs. All of the key mathematical ideas came from the authors who take full responsibility for all of the content of this paper.

\section{Fixed facets in Bruhat--Tits buildings}\label{sec:local}

Throughout this section $F$ is a non-archimedean local field with finite residue field, $\bG$ is an absolutely almost simple, simply connected $F$--group of absolute rank $r_{\bG}$ and relative rank $\rho\le r_{\bG}$, and $\mathcal B$ is the Bruhat--Tits building of $\bG(F)$ \cite{Tits,PR}. We first collect the requisite facts about $\mathcal B$ in the language of \cite{AB}. The main result needed from this section is Lemma \ref{lem:local} which is likely known to experts. 

Since $\bG$ is absolutely almost simple, the affine Weyl group $W$ of $\bG(F)$ is an irreducible Coxeter group with a set $S$ of simple reflections of size $\rho+1$, and $\mathcal B$ is a locally finite simplicial complex of dimension $\rho$. If $\rho=0$ then $\mathcal B$ is a point and $S$ is empty; the statements below are vacuous in that case, and we assume $\rho\ge1$ whenever it matters. The open simplices of $\mathcal B$ are its \textbf{facets}, the facets of dimension $\rho$ are \textbf{chambers}, and the codimension-one faces of chambers are \textbf{panels}. Every vertex carries a \textbf{type} in $S$, every chamber has exactly one vertex of each type, and the \textbf{type} $\tau(e)$ of a facet $e$ is the set of types of its vertices, so that $\dim e=|\tau(e)|-1$ and a chamber has exactly one face of each type $J\subseteq S$. The \textbf{panel of type $s$} of a chamber $d$ is the face of $d$ not containing the vertex of $d$ of type $s$, and two chambers are \textbf{$s$--adjacent} when they share their panels of type $s$. A facet $e$ is a face of a chamber $d$ precisely when $e$ lies in the closure $\overline d$. The building is \textbf{thick}, so every panel lies in at least three chambers; more precisely a panel of type $s$ lies in $q_s+1$ chambers, where $q_s\ge2$ is a power of the order of the residue field depending only on $s$. The building is covered by \textbf{apartments}, subcomplexes isomorphic to the Coxeter complex of $(W,S)$, and any two chambers lie in a common apartment. In an apartment $A$ the group $W$ acts simply transitively on chambers. For a chamber $d$ of $A$ and $s\in S$ there is a reflection in $W$ whose fixed set in $A$ is the wall through the panel of $d$ of type $s$; it fixes that panel pointwise and moves the vertex of $d$ of type $s$. A \textbf{gallery} of type $(s_1,\dots,s_l)$ from $d$ to $d'$ is a sequence of chambers $d=d_0,d_1,\dots,d_l=d'$ with $d_{i-1}$ and $d_i$ distinct and $s_i$--adjacent, and the \textbf{gallery distance} $\operatorname{d}(d,d')$ is the least length of such a gallery. The type of a minimal gallery from $d$ to $d'$ is a reduced word, and the element $\delta(d,d')=s_1\cdots s_l\in W$ it represents depends only on $d$ and $d'$. This is the \textbf{Weyl distance} and $\operatorname{d}(d,d')$ is the Coxeter length $\ell(\delta(d,d'))$ \cite[Ch.~4--5]{AB}. We need one property of the Weyl distance. Fix a chamber $c$. If $\pi$ is a panel of type $s$ and $d_0$ is the chamber of $\pi$ nearest to $c$, then
\begin{equation}\label{eq:WD}
\delta(c,d)=\delta(c,d_0)s\quad\text{and}\quad\ell(\delta(c,d_0)s)=\ell(\delta(c,d_0))+1\qquad\text{for every chamber $d\ne d_0$ of $\pi$.}
\end{equation}
In particular $d_0$ is the unique chamber of $\pi$ whose Weyl distance from $c$ is shortest, and the other $q_s$ chambers of $\pi$ all have the same Weyl distance from $c$. For a facet $e$ the \textbf{residue} of $e$ is the set of chambers having $e$ as a face. It contains a unique chamber $c_e$ at minimal gallery distance from $c$, the \textbf{projection} of $c$ onto $e$ \cite[Ch.~4--5]{AB}. If $g$ is a simplicial automorphism of $\mathcal B$ then $g$ preserves gallery distance, so $g$ carries the residue of $e$ to that of $ge$ and $gc_e$ is the projection of $gc$ onto $ge$.

The group $\bG(F)$ acts on $\mathcal B$ by type-preserving simplicial automorphisms, and it acts transitively on pairs consisting of an apartment and a chamber in it. Fix a chamber $c$ and an apartment $A$ containing $c$. The stabilizer $I$ of $c$ is an \textbf{Iwahori subgroup}, the stabilizer $N$ of $A$ acts on $A$ through a surjection $N\to W$ with kernel $N\cap I$, and $(\bG(F),I,N)$ is a BN-pair with Weyl group $W$ \cite{Tits}. Note that simple connectivity ensures that the Weyl group of the BN-pair is $W$ itself rather than an extension of it. The Bruhat decomposition $\bG(F)=\bigsqcup_{w\in W}IwI$ implies that the $I$--orbits on chambers are exactly the sets
\[ C_w=\{d:\delta(c,d)=w\},\qquad w\in W, \]
since $\delta(c,gc)=w$ precisely when $g\in IwI$ \cite[Ch.~6]{AB}. For a facet $f$ the \textbf{parahoric subgroup} $P_f$ is the stabilizer of $f$ in $\bG(F)$. As the action preserves types, an element that maps a facet to itself fixes each of its vertices, and hence fixes the closed facet pointwise. In particular, $P_f$ is the pointwise stabilizer of $\overline f$, and an element fixing a single interior point of a facet lies in the parahoric of that facet. If $f$ is a face of $c$ then $I\subseteq P_f$.

\begin{lemma}\label{lem:orbits}
If $d$ is a chamber with $\delta(c,d)=w$ and $w=s_1\cdots s_l$ is a reduced word, then the $I$--orbit of $d$ is $C_w$ and $|C_w|=q_{s_1}\cdots q_{s_l}\ge2^l$. In particular $c$ is the only chamber fixed by $I$, and a chamber whose $I$--orbit has at most $m$ elements lies at gallery distance at most $\lfloor\log_2m\rfloor$ from $c$.
\end{lemma}

\begin{proof}
To begin, the first assertion is immediate from the Bruhat decomposition and the inequality follows from $q_s\ge2$. We prove the product formula by induction on $l$, the case $l=0$ being $C_1=\{c\}$. Let $l\ge1$, put $s=s_l$ and $w'=s_1\cdots s_{l-1}$, so that $\ell(w')=l-1$ and $w=w's$. For $d\in C_w$ let $\pi$ be the panel of $d$ of type $s$ and let $d_0$ be the chamber of $\pi$ nearest to $c$. The last two chambers of a minimal gallery from $c$ to $d$ are $s$--adjacent, so $\pi$ contains a chamber at gallery distance $l-1$ from $c$ and $d\ne d_0$. By \eqref{eq:WD}, $w=\delta(c,d_0)s$, hence $\delta(c,d_0)=ws=w'$ and $d_0\in C_{w'}$. This defines a map $\varphi\colon C_w\to C_{w'}$, $d\mapsto d_0$. Now let $d'\in C_{w'}$ and let $\pi'$ be its panel of type $s$. If $d'$ were not the chamber of $\pi'$ nearest to $c$, then \eqref{eq:WD} would give $w'=us$ with $\ell(us)=\ell(u)+1$, so $\ell(w's)=\ell(u)=\ell(w')-1$, contradicting $\ell(w's)=\ell(w)=\ell(w')+1$. So $d'$ is the nearest chamber of $\pi'$, and by \eqref{eq:WD} the other $q_s$ chambers of $\pi'$ lie in $C_{w's}=C_w$ and are sent to $d'$ by $\varphi$. Conversely, if $\varphi(d)=d'$ then $d$ and $d'$ are $s$--adjacent, so $d$ lies on $\pi'$. Hence every fiber of $\varphi$ has exactly $q_s$ elements and $|C_w|=q_s|C_{w'}|$, which completes the induction. If $I$ fixes $d$ then $|C_w|=1$, forcing $l=0$ and $d=c$. If $|C_w|\le m$ then $2^l\le m$, so $l\le\lfloor\log_2m\rfloor$.
\end{proof}

\begin{lemma}\label{lem:projection}
Let $e$ be a facet.
\begin{enumerate}
\item[(i)] For $g\in I$ we have $c_{ge}=gc_e$.
\item[(ii)] The map $e'\mapsto c_{e'}$ is injective on the $I$--orbit of $e$, so the $I$--orbits of $e$ and of $c_e$ have the same size.
\item[(iii)] If $I$ fixes $e$ then $e$ is a face of $c$.
\end{enumerate}
\end{lemma}

\begin{proof}
We start with part (i). Since $g$ fixes $c$, the chamber $gc_e$ is the projection of $gc=c$ onto $ge$, as noted above. Next, we prove part (ii). By (i) the map is $I$--equivariant, so it carries the $I$--orbit of $e$ onto the $I$--orbit of $c_e$. The facets in the orbit of $e$ all have type $\tau(e)$ because the action preserves types, and $ge$ is a face of $c_{ge}$. If $c_{ge}=c_{g'e}$ then $ge$ and $g'e$ are faces of the same chamber of the same type, so they coincide. Finally, we prove part (iii). If $I$ fixes $e$ then by (ii) it fixes $c_e$. If follow by Lemma~\ref{lem:orbits} that $c_e=c$ and thus $e$ is a face of $c_e=c$ as desired. 
\end{proof}

\begin{lemma}\label{lem:fixed}
Let $f$ be a facet. The fixed set of $P_f$ in $\mathcal B$ is the closure $\overline f$, and $f$ is the only facet of dimension $\dim f$ fixed pointwise by $P_f$. Moreover an automorphism $g$ of $\mathcal B$ that normalizes the action of $\bG(F)$ satisfies $gP_fg^{-1}=P_f$ precisely when $gf=f$.
\end{lemma}

\begin{proof}
Choose a chamber $c$ with $f$ a face of $c$ and an apartment $A$ containing $c$, and let $I$ and $N$ be as above. To begin, clearly $P_f$ fixes $\overline f$ pointwise. For the reverse inclusion, if $x$ is a point fixed by $P_f$ and $e$ is the facet containing $x$ in its interior, then $P_f$ fixes $e$ pointwise, and since $I\subseteq P_f$, Lemma~\ref{lem:projection}(iii) shows that $e$ is a face of $c$. By way of contradiction, if $e$ is not a face of $\overline f$, then there is a type $s\in\tau(e)\setminus\tau(f)$. As $s\notin\tau(f)$, the facet $f$ lies in the panel of $c$ of type $s$. If $n\in N$ represents the reflection of $A$ fixing that panel pointwise, then $n$ fixes $\overline f$ pointwise and so $n\in P_f$. However, $n$ moves the vertex of $c$ of type $s$, which is a vertex of $e$. This contradicts the fact that $P_f$ fixes $e$ pointwise. Hence $e$ is a face of $\overline f$, so $x\in\overline f$, and the fixed set of $P_f$ is $\overline f$. The only facet of dimension $\dim f$ in $\overline f$ is $f$. For the last assertion, $gP_fg^{-1}$ is the stabilizer of $gf$ in $\bG(F)$, that is, $P_{gf}$, so its fixed set is $\overline{gf}$. If $gP_fg^{-1}=P_f$ then $\overline{gf}=\overline f$, and $gf$ is the unique facet of top dimension in this closure, so $gf=f$. The converse is clear.
\end{proof}

The last assertion applies to the action of $\bG_{\mathrm{ad}}(F)$ on $\mathcal B$, which need not preserve types. This is why the next lemma needs to counts facets of a given dimension rather than of a given type.

\begin{lemma}\label{lem:local}
If $f$ is a facet and $K\subseteq P_f$ is a subgroup of index $m$, then $K$ fixes pointwise at most $m^{2r_{\bG}+3}$ facets of dimension $\dim f$.
\end{lemma}

\begin{proof}
If $\rho=0$ the building is a point and there is nothing to prove, and if $m=1$ then $K=P_f$ and the claim is part of Lemma~\ref{lem:fixed}. So assume $\rho\ge1$ and $m\ge2$. Choose a chamber $c$ with a face $f$ of $c$, and let $I\subseteq P_f$ be its stabilizer. Put $b=r_{\bG}+1$, so that $|S|=\rho+1\le b$, and put $L=\lfloor\log_2m\rfloor$. If $e$ is a facet fixed pointwise by $K$, then $K\subseteq P_f\cap P_e$, so the $P_f$--orbit of $e$ has $[P_f:P_f\cap P_e]\le[P_f:K]=m$ elements. The $I$--orbit of $e$ is contained in its $P_f$--orbit, so it has at most $m$ elements, and by Lemma~\ref{lem:projection}(ii) the same holds for the $I$--orbit of $c_e$. By Lemma~\ref{lem:orbits}, $c_e$ lies in $C_w$ for some $w\in W$ with $\ell(w)\le L$ and $|C_w|\le m$, and $e$ is a face of $c_e$. To count the possibilities, note that an element of $W$ of length at most $L$ is a product of $L$ factors from $S\cup\{1\}$, so there are at most $(b+1)^L$ such elements. For each such $w$ with $|C_w|\le m$ there are at most $m$ choices of the chamber $c_e$, and $e$ is one of the at most $2^{|S|}\le2^b$ faces of $c_e$. Hence $K$ fixes pointwise at most $2^b\,m\,(b+1)^L$ facets of any dimension. Since $m\ge2$ we have $2^b\le m^b$, and since $\log_2(b+1)\le b$ we have $(b+1)^L\le(b+1)^{\log_2m}=m^{\log_2(b+1)}\le m^b$. Therefore
\[ 2^b\,m\,(b+1)^L\le m^{2b+1}=m^{2r_{\bG}+3}.\qedhere \]
\end{proof}

\section{Counting conjugators and the proof of Theorem \ref{thm:main}}\label{sec:global}

In this section, we prove Theorem \ref{thm:main}. The result needed in the proof of Theorem \ref{thm:main} is Proposition \ref{prop:transporters}. Before proving Proposition \ref{prop:transporters}, we provide the requisite background language and material for lattices. Throughout this section, $Z(H)=1$ unless stated otherwise.

We recall the description of maximal arithmetic lattices due to Borel--Prasad \cite{BP}. Let $k$ be a number field, let $\bG$ be an absolutely almost simple, simply connected $k$--group, and let $\pi\colon\prod_{v\mid\infty}\bG(k_v)\to H$ be a continuous surjective homomorphism with compact kernel (which is the compact factors and the center). An \textbf{irreducible arithmetic lattice in $H$} is a subgroup commensurable with $\pi(\bG(\mathcal O_k))$ for some $\mathbf{G}$ and $\pi$, and every irreducible arithmetic lattice in $H$ arises this way. The complexified Lie algebra of $H$ is a sum of copies of the complexified Lie algebra of $\bG$, so the absolute rank of $\bG$ is at most $r$. For a finite place $v$ of $k$, let $\mathcal B_v$ be the Bruhat--Tits building of $\bG(k_v)$. A family $(P_v)_v$ of parahoric subgroups $P_v\subseteq\bG(k_v)$, indexed by the finite places of $k$, is \textbf{coherent} if $P=\prod_vP_v$ is an open subgroup of $\bG(\mathbf A_f)$. By Lemma~\ref{lem:fixed} each $P_v$ is the parahoric of a unique facet $f_v$ of $\mathcal B_v$, and we write $\mathbf f=(f_v)_v$. The \textbf{principal arithmetic subgroup} attached to the family is
\[\Omega=\bG(k)\cap P, \]
where $\bG(k)$ sits diagonally in $\bG(\mathbf A_f)$, and $\Omega_H=\pi(\Omega)$ is an arithmetic lattice in $H$. By \cite[Proposition~1.4(iv)]{BP}, every maximal arithmetic lattice in $H$ is of the form $N_H(\Omega_H)$ for some coherent family.

Since $\mathbf{G}$ is simply connected and absolutely almost simple, and $\prod_{v\mid\infty}\mathbf{G}(k_v)$ is not compact, it follows from strong approximation \cite[Theorem~7.12]{PR} that $\mathbf{G}(k)$ is dense in $\mathbf{G}(\mathbf{A}_f)$ and hence $\Omega$ is dense in $P$. The adjoint group $\bG_{\mathrm{ad}}(k)$ acts on $\bG$ by $k$--automorphisms, hence on $\bG(k)$ and on each $\bG(k_v)$, and therefore on each $\mathcal B_v$ by automorphisms that normalize the action of $\bG(k_v)$ but need not preserve types. The commensurator $\Comm_H(\Omega_H)$ consists of the elements $h\in H$ for which conjugation by $h$ on $H$ is induced by an element of $\bG_{\mathrm{ad}}(k)$, which is then unique (see \cite{Borel} and also \cite[\S5]{BL}). We identify $\Comm_H(\Omega_H)$ with the corresponding subgroup of $\bG_{\mathrm{ad}}(k)$. Under this identification $\pi(g\delta g^{-1})=h\pi(\delta)h^{-1}$ for $\delta\in\bG(k)$ when $g$ corresponds to $h$, and an element of $\bG(k)$ corresponds to its image in $\bG_{\mathrm{ad}}(k)$, so it acts on each $\mathcal B_v$ by its usual type-preserving action. 

\begin{lemma}\label{lem:stabilizer}
If $\Lambda=N_H(\Omega_H)$ is a maximal lattice, with $\Omega$, $P$ and $\mathbf f$ as above, then $\Lambda\subseteq\Comm_H(\Omega_H)$, and the stabilizer of $\mathbf f$ in $\Comm_H(\Omega_H)$ is $\Lambda$.
\end{lemma}

\begin{proof}
The assertion $\Lambda\subseteq\Comm_H(\Omega_H)$ is by definition. Let $g\in\Comm_H(\Omega_H)$ correspond to $h\in H$. If $g$ preserves each $f_v$, then $gP_vg^{-1}=P_{gf_v}=P_v$ for every $v$. Additionally, as $g$ also preserves $\bG(k)$, we get 
\[ g\Omega g^{-1}=\bG(k)\cap\prod_vgP_vg^{-1}=\Omega. \] 
Applying $\pi$ gives $h\Omega_Hh^{-1}=\Omega_H$, so $h\in\Lambda$. For the reverse inclusion, take $h\in\Lambda$. To begin, as the kernel of $\pi$ on $\bG(k)$ is central and central elements act trivially on every $\mathcal B_v$, the kernel must be contained in every $P_v$. Consequently, $\Omega$ is the full preimage of $\Omega_H$ in $\bG(k)$. Since $g\Omega g^{-1}$ is the full preimage of $h\Omega_Hh^{-1}=\Omega_H$, we get $g\Omega g^{-1}=\Omega$. Taking closures in $\bG(\mathbf A_f)$ and using that $\Omega$ is dense in $P$, we get $gPg^{-1}=P$. As the action of $g$ on $\bG(\mathbf A_f)$ is the product of its actions on the factors $\bG(k_v)$, we see that $gP_vg^{-1}=P_v$ for every $v$, and Lemma~\ref{lem:fixed} gives $gf_v=f_v$.
\end{proof}

\begin{lemma}\label{lem:closure}
In the setting of Lemma~\ref{lem:stabilizer}, let $\Delta<\Lambda$ be a subgroup of finite index and put $n=[\Lambda:\Delta]$. If $\widetilde\Delta$ is the preimage of $\Delta\cap\Omega_H$ in $\Omega$, $K$ is the closure of $\widetilde\Delta$ in $P$, $K_v$ is the projection of $K$ to $P_v$, and $m_v=[P_v:K_v]$, then $K$ is an open subgroup of $P$, $K_v=P_v$ for all but finitely many $v$, and
\[\prod_vm_v=\bigl[P:\textstyle\prod_vK_v\bigr]\le[P:K]\le n. \]
\end{lemma}

\begin{proof}
Since $\widetilde\Delta$ is the full preimage of $\Delta\cap\Omega_H$, the map $\pi$ induces a bijection $\Omega/\widetilde\Delta\to\Omega_H/(\Delta\cap\Omega_H)$, and the inclusion $\Omega_H\subseteq\Lambda$ induces an injection $\Omega_H/(\Delta\cap\Omega_H)\to\Lambda/\Delta$. Hence $[\Omega:\widetilde\Delta]\le n$. Given $\omega_1,\dots,\omega_t$ coset representatives, $t\le n$, the closures $\omega_iK$ of the cosets $\omega_i\widetilde\Delta$ are closed and cover the closure of $\Omega$, which is $P$. Hence $[P:K]\le t\le n$, and a closed subgroup of finite index in the compact group $P$ is open. An open subgroup of $P$ contains $\prod_{v\notin T}P_v$ for a finite set $T$ of places, so $K_v=P_v$ for $v\notin T$. Finally $K\subseteq\prod_vK_v\subseteq P$, so $[P:\prod_vK_v]\le[P:K]$, and $[P:\prod_vK_v]=\prod_{v\in T}[P_v:K_v]=\prod_vm_v$.
\end{proof}

\begin{lemma}\label{lem:move}
In the setting of Lemma~\ref{lem:closure}, if $h\in H$ satisfy $h\Delta h^{-1}\subseteq\Lambda$, then $h\in\Comm_H(\Omega_H)$. Moreover, if $g\in\bG_{\mathrm{ad}}(k)$ corresponds to $h$, then for every $v$ the group $K_v$ fixes the facet $g^{-1}f_v$ of $\mathcal B_v$ pointwise, and $\dim g^{-1}f_v=\dim f_v$.
\end{lemma}

\begin{proof}
The group $h\Delta h^{-1}$ is a lattice contained in $\Lambda$, so it has finite index in $\Lambda$, and it has finite index in $h\Lambda h^{-1}$. Hence $\Lambda$ and $h\Lambda h^{-1}$ are commensurable, so $h\in\Comm_H(\Lambda)=\Comm_H(\Omega_H)$. Note that if $\delta\in\widetilde\Delta$, then $\pi(g\delta g^{-1})=h\pi(\delta)h^{-1}\in h\Delta h^{-1}\subseteq\Lambda$ and the element $g\delta g^{-1}$ of $\bG(k)$ corresponds to $\pi(g\delta g^{-1})\in\Lambda\subseteq\Comm_H(\Omega_H)$. By Lemma~\ref{lem:stabilizer} $\delta$ stabilizes $\mathbf f$ and since $\delta \in \bG(k)$, it preserves types and fixes each $f_v$ pointwise. Hence $g\delta g^{-1}\in P_v$ for every $v$ and thus $\delta\in g^{-1}P_vg=P_{g^{-1}f_v}$, so $\delta$ fixes $g^{-1}f_v$ pointwise. As this holds for every $\delta\in\widetilde\Delta$ and $\prod_vP_{g^{-1}f_v}$ is closed in $\bG(\mathbf A_f)$, we see that $K\subseteq\prod_vP_{g^{-1}f_v}$ and $K_v\subseteq P_{g^{-1}f_v}$. Finally, the dimension is preserved as $g^{-1}$ acts on $\mathcal B_v$ by a simplicial automorphism.
\end{proof}

The next two lemmas allow for $Z(H)$ to be finite. The first, which is the following, is straightforward.

\begin{lemma}\label{lem:maximal}
Assume $Z(H)$ is finite. If $\Gamma<H$ is an irreducible arithmetic lattice, then every discrete subgroup $\Gamma \leq \Lambda < H$ satisfies $[\Lambda:\Gamma] \leq \covol_H(\Gamma)/\eta_H$. In particular, there exists a maximal lattice $\Gamma \subseteq \Lambda$ that is also irreducible arithmetic lattice and contains $Z(H)$.
\end{lemma}

\begin{lemma}\label{lem:center}
Assume $Z(H)$ is finite. If $\Lambda$ is a maximal lattice in $H$, $\Delta<\Lambda$ has index $n$, and $\overline H=H/Z(H)$, with $\overline\Lambda$ and $\overline\Delta$ the images of $\Lambda$ and $\Delta$, then $\overline\Lambda$ is a maximal lattice in $\overline H$ with full preimage $\Lambda$, $[\overline\Lambda:\overline\Delta]\le n$, the quotient map induces a bijection $\Lambda\backslash H\to\overline\Lambda\backslash\overline H$, and it carries $\{h\in H:h\Delta h^{-1}\subseteq\Lambda\}$ into $\{\bar h\in\overline H:\bar h\overline\Delta\bar h^{-1}\subseteq\overline\Lambda\}$.
\end{lemma}

\begin{proof}
By Lemma~\ref{lem:maximal}, $Z(H) \subseteq \Lambda$ and so $\Lambda$ is the full preimage of $\overline\Lambda$. That $\overline{\Lambda}$ is maximal lattice is clear. The map $\Lambda/\Delta\to\overline\Lambda/\overline\Delta$ is surjective, giving the index bound. Since $\Lambda$ is the full preimage of $\overline\Lambda$, two elements of $H$ lie in the same coset of $\Lambda$ precisely when their images lie in the same coset of $\overline\Lambda$, which gives the bijection of coset spaces. The last assertion is clear.
\end{proof}

Finally, the main result of this section needed for the proof of Theorem \ref{thm:main}. 

\begin{proposition}\label{prop:transporters}
Assume $Z(H)$ is finite and let $\Gamma<H$ be an irreducible arithmetic lattice and $\Delta<\Gamma$ a subgroup of finite index. If $\Lambda$ is a maximal lattice containing $\Gamma$ with $n=[\Lambda:\Delta]$, then
\[\mathcal T(\Delta,\Lambda)=\{h\in H:h\Delta h^{-1}\subseteq\Lambda\} \]
is a union of at most $n^{a_H}$ cosets of the form $\Lambda h$.
\end{proposition}

\begin{proof}
Suppose first that $H$ has trivial center. By Lemma~\ref{lem:maximal} and \cite[Proposition~1.4(iv)]{BP} we may write $\Lambda=N_H(\Omega_H)$ for a principal arithmetic subgroup $\Omega$ attached to a coherent family $(P_v)_v$ with facets $\mathbf f=(f_v)_v$, and $\bG$ has absolute rank at most $r$. Let $K_v$ and $m_v$ be as in Lemma~\ref{lem:closure}. Consider
\[ \Phi\colon\Lambda\backslash\mathcal T(\Delta,\Lambda)\longrightarrow\prod_v\mathcal B_v,\qquad\Lambda h\longmapsto(g^{-1}f_v)_v, \]
where $g$ corresponds to $h$ as in Lemma~\ref{lem:move}. The map is well defined and injective by Lemma~\ref{lem:stabilizer}. To see it is injective, for $\lambda\in\Lambda$ the element corresponding to $\lambda h$ is $g_\lambda g$ with $g_\lambda$ stabilizing $\mathbf f$, so $(g_\lambda g)^{-1}\mathbf f=g^{-1}\mathbf f$. In particular, if $g^{-1}\mathbf f=g'^{-1}\mathbf f$ for $h,h'\in\mathcal T(\Delta,\Lambda)$, then $h'h^{-1}$ lies in $\Comm_H(\Omega_H)$ and stabilizes $\mathbf f$, so $h'h^{-1}\in\Lambda$ and $\Lambda h=\Lambda h'$. Hence the map is injective. Now, by Lemma~\ref{lem:move}, the $v$--coordinate of a point in the image of $\Phi$ is a facet of dimension $\dim f_v$ fixed pointwise by $K_v$. By Lemma~\ref{lem:local} there are at most $m_v^{2r_{\bG}+3}\le m_v^{a_H}$ such facets, and by Lemma~\ref{lem:fixed} the only one is $f_v$ when $m_v=1$, which happens for all but finitely many $v$. Hence the image of $\Phi$ has at most $\prod_vm_v^{a_H}=(\prod_vm_v)^{a_H}\le n^{a_H}$ elements by Lemma~\ref{lem:closure}. If $H$ has finite center, Lemma~\ref{lem:center} identifies $\Lambda\backslash\mathcal T(\Delta,\Lambda)$ with a subset of $\overline\Lambda\backslash\mathcal T(\overline\Delta,\overline\Lambda)$ in the centerless group $\overline H$, where $[\overline\Lambda:\overline\Delta]\le n$, and the case already treated gives the bound.
\end{proof}

\begin{proof}[Proof of Theorem~\ref{thm:main}]
Let $\Lambda$ and $n$ be as in Proposition~\ref{prop:transporters}. If $h\Delta h^{-1}\subseteq\Gamma$ then $h\in\mathcal T(\Delta,\Lambda)$. Moreover, the coset $\Lambda h$ contributes a single $\Lambda$--conjugacy orbit of subgroups of size at most $[\Lambda:h\Delta h^{-1}]=n$. Hence at most $n^{a_H+1}$ subgroups of $\Lambda$, and so at most that many subgroups of $\Gamma$, are conjugate to $\Delta$ in $H$. Since
\[ n=\frac{\covol_H(\Delta)}{\covol_H(\Lambda)}\le\frac{\covol_H(\Delta)}{\eta_H}, \]
the theorem follows.
\end{proof}

\section{Isometric finite covers}

Let $\widetilde{X}$ be a symmetric space of noncompact type with a fixed $\Isom(\widetilde{X})$--invariant metric and put $H=\Isom(\widetilde{X})^\circ$. Note that the ratio of the Riemannian volume of a quotient of $\widetilde{X}$ to its Haar covolume in $H$ is a constant, and $\Isom(\widetilde{X})$ has finitely many components.

\begin{corollary}\label{cor:covers}
There is a constant $C_{\widetilde{X}}$ with the following property. If $\Gamma<H$ is an irreducible arithmetic lattice with $X=\Gamma\backslash \widetilde{X}$ and $Y$ is a connected orbifold that admits a finite cover of $X$, then the number of inequivalent coverings $Y \to X$ is at most $C_{\widetilde{X}}\vol(Y)^{a_H+1}$.
\end{corollary}

\begin{proof}
To begin, we  have $Y=\Delta\backslash \widetilde{X}$ and fix a covering map $Y \to X$. The covering map $Y\to X$ lifts to an isometry $g$ of $\widetilde{X}$, which descends precisely when $g\Delta g^{-1}\subseteq\Gamma$, and two lifts give the same map precisely when they differ by left multiplication by an element of $\Gamma$. This identifies the set of maps with
\[ \Gamma\backslash\{g\in\Isom(\widetilde{X}):g\Delta g^{-1}\subseteq\Gamma\}. \]
Let $\Lambda$ and $n$ be as in Proposition~\ref{prop:transporters}. The lifts in $H$ lie in $\mathcal T(\Delta,\Lambda)$, which is a union of at most $n^{a_H}$ cosets $\Lambda h$, each containing $[\Lambda:\Gamma]\le n$ cosets $\Gamma g$. In any other component of $\Isom(\widetilde{X})$ containing a lift $g_0$, write $g=hg_0$ with $h\in H$ and apply the same argument to $g_0\Delta g_0^{-1}\subseteq\Gamma$, whose index in $\Lambda$ is again $n$ as conjugation by $g_0$ preserves the Riemannian volume of quotients. Multiplying $n^{a_H+1}$ by the number of components and converting Haar covolume to Riemannian volume gives $C_{\widetilde{X}}$. Finally, precomposing with an isometry of $Y$ can only identify covering maps, and every cover that is isometric to $Y$ arises from one of the maps above.
\end{proof}

When $\widetilde{X}$ is not the hyperbolic plane, Mostow--Prasad rigidity \cite{Mostow,Prasad,Margulis} realizes an abstract isomorphism between the orbifold fundamental groups of two finite covers of $X$ by an isometry of $\widetilde{X}$. With this normalization the same polynomial bounds the number of equivalence classes of covers of $X$ whose orbifold fundamental group is isomorphic to a given one.



\bigskip

\noindent Department of Mathematics, Purdue University, West Lafayette, IN 47907

\noindent D. B. McReynolds \texttt{dmcreyno@purdue.edu}, Brian Wen, \texttt{wen190@purdue.edu}


\end{document}